\documentclass[11pt,letterpaper]{article}
\usepackage[T1]{fontenc}
\usepackage[utf8]{inputenc}
\usepackage{lmodern,amsmath,amssymb,amsthm,mathtools,microtype}
\usepackage[letterpaper,top=.96in,bottom=.94in,left=1.1in,right=1.1in,footskip=.38in]{geometry}
\usepackage{xcolor}
\definecolor{linkink}{HTML}{244F62}
\usepackage[unicode,colorlinks=true,allcolors=linkink,bookmarksnumbered=true]{hyperref}
\hypersetup{pdftitle={Counterexamples to the pure-jump formulation of Getoor's conjecture},
 pdfauthor={Wei Sun},pdfsubject={Hunt's hypothesis for pure-jump Lévy processes},
 pdfkeywords={Getoor's conjecture, Hunt's hypothesis, subordinator, Fourier energy}}
\newtheorem{theorem}{Theorem}[section]
\newtheorem{proposition}[theorem]{Proposition}
\newtheorem{corollary}[theorem]{Corollary}
\newtheorem{lemma}[theorem]{Lemma}
\numberwithin{equation}{section}
\newcommand{\R}{\mathbb R}
\newcommand{\Z}{\mathbb Z}
\newcommand{\E}{\mathbb E}
\newcommand{\Prob}{\mathbb P}
\newcommand{\HH}{\mathrm{(H)}}
\newcommand{\1}{\mathbf 1}
\DeclareMathOperator{\sinc}{sinc}
\newcommand{\doi}[1]{\href{https://doi.org/#1}{doi:\nolinkurl{#1}}}
\title{\vspace{-2.05\baselineskip}\LARGE Counterexamples to the pure-jump formulation\\[2pt]
  of Getoor's conjecture}
\author{Wei Sun\\[3pt]
  \small Department of Mathematics and Statistics\\
  \small Concordia University\\
  \small Montreal, H3G 1M8, Canada\\
  \small\href{mailto:wei.sun@concordia.ca}{\texttt{wei.sun@concordia.ca}}}
\date{}
\begin{document}
\maketitle
\vspace{-1.05\baselineskip}
\begin{abstract}
Getoor conjectured that essentially all Lévy processes satisfy Hunt's hypothesis \(\HH\), with possible exceptions among highly nonsymmetric processes such as uniform motions. Hu and Sun asked whether every pure-jump subordinator with infinite Lévy measure satisfies \(\HH\), and more generally whether every pure-jump Lévy process satisfies it. We give a negative answer to both questions. Our counterexample is a driftless subordinator with a strictly positive smooth Lévy density, bounded smooth transition densities at every positive time, and Lebesgue resolvent densities. To prove that \(\HH\) fails, we exhibit a singular continuous probability measure whose Fourier \(1\)-energy is finite and whose \(\lambda\)-energy has a positive limit as \(\lambda\to\infty\). By results of Rao and of Blumenthal and Getoor, this limit must be zero if the process satisfies \(\HH\). The same measure gives a two-sided counterexample for each \(r>1\), with Lévy density \(j\) satisfying \(j(x)=rj(-x)>0\) for every \(x>0\).
\end{abstract}
\smallskip
\noindent\textit{2020 Mathematics Subject Classification.} 60G51, 60J45.\\
\textit{Keywords.} Getoor's conjecture, Hunt's hypothesis, subordinator, semipolar set, Fourier energy.

\section{Introduction}\label{sec:intro}
Hunt's hypothesis \(\HH\) says that every semipolar set of a Markov process is polar. For a Lévy process \(X\), write \(T_B=\inf\{t>0:X_t\in B\}\), and let \(\Prob^x\) denote the law of \(X\) started at \(x\). A set is polar if it is contained in a nearly Borel set \(B\) with \(\Prob^x(T_B<\infty)=0\) for every \(x\). It is thin if a nearly Borel superset \(B\) can be chosen with \(\Prob^x(T_B=0)=0\) for every \(x\). A set is semipolar if it is contained in a countable union of thin sets.

Bertoin \cite[p.~70]{Bertoin} described the question of which Lévy processes satisfy \(\HH\) as the major open problem in their potential theory. Getoor conjectured some sixty years ago that \emph{essentially all} Lévy processes satisfy \(\HH\), allowing for exceptions among highly nonsymmetric processes such as deterministic uniform motions \cite{Rao,Survey}. He left the class of exceptions unspecified.

For subordinators, Hu and Sun \cite[Proposition~1.6]{HS12} proved that zero drift is necessary for \(\HH\). They later asked whether this condition is sufficient when the Lévy measure is infinite, and more generally whether every pure-jump Lévy process satisfies \(\HH\) \cite[§5, Question~5]{Survey}. The latter question was also posed by Hu, Sun and Wang \cite[question following Remark~5.4]{HSW}. We use their finite-variation convention, under which a pure-jump process started at zero is the absolutely convergent sum of its jumps. The following theorem answers both questions in the negative.

\begin{theorem}\label{thm:main}
There exists a driftless subordinator \(X\) with infinite Lévy measure \(\Pi\) and \(\int_0^\infty x\,\Pi(dx)<\infty\) which fails \(\HH\). Its Lévy density is strictly positive and \(C^\infty\) on \((0,\infty)\). For every \(t>0\), \(X_t\) has a \(C^\infty\) density on \(\R\) with all derivatives bounded. Every positive-order resolvent of \(X\) admits a Lebesgue density.
\end{theorem}

By Glover and Rao \cite{GR}, if a subordinator \(S\) satisfies \(\HH\), then so does \((Z_{S_t})_{t\ge0}\) for every independent standard Markov process \(Z\) (see also \cite[Theorem~1.2]{HSW}). Examples satisfying \(\HH\) include driftless special subordinators, whose renewal measures have decreasing densities on \((0,\infty)\), and locally quasi-stable subordinators \cite[Theorem~3.3 and Proposition~3.5]{HSZ}. The subordinator in Theorem~\ref{thm:main} has Blumenthal--Getoor index zero. Combining \(X\) with an independent copy gives two-sided examples.

\begin{corollary}\label{cor:reflection}
For every \(r>1\) there is a real, finite-variation pure-jump Lévy process that fails \(\HH\) and has a strictly positive \(C^\infty\) Lévy density \(j_r\) on \(\R\setminus\{0\}\) satisfying
\[
                        j_r(x)=rj_r(-x)\qquad(x>0).
\]
It has infinite jump activity in both directions, bounded smooth transition densities at every positive time, and Lebesgue resolvent densities.
\end{corollary}

In Corollary~\ref{cor:reflection}, the ratio \(j_r(x)/j_r(-x)\) is constant for \(x>0\) and can be as close to one as we please. We show in Section~\ref{sec:scope} that the corresponding exponents violate the Kanda--Forst bound. In every dimension \(d\ge2\), the product of \(d\) independent copies of \(X\) has smooth transition densities and fails \(\HH\), since \(\HH\) passes to coordinate projections by Hu and Sun \cite[Lemma~3.4]{HS18}. In infinite dimensions, Fitzsimmons \cite[Theorem~1 and Proposition~1]{Fitz14} used the quadratic variation of the state to exhibit a semipolar, nonpolar set for Gross' Brownian motion on Wiener space.

\subsection*{The construction}
Write \(\E^0 e^{i\xi X_t}=e^{-t\psi(\xi)}\), and let \(E_\lambda\) denote the Fourier energy defined in \eqref{eq:energy}. For their example with \(\alpha=3/4\), Hu, Sun and Zhang \cite[§5.2, (5.35)--(5.36)]{HSZ} found a signed measure of finite \(1\)-energy whose \(\lambda\)-energies are unbounded. This showed that Rao's growth condition fails. Proposition~\ref{prop:energy} requires a positive measure. We obtain such a probability measure \(\nu\) from products of nonnegative trigonometric polynomials.

To each digit vector \(\ell\) we associate two integers \(Q(\ell)\) and \(k(\ell)\). The intervals centered at \(2\pi Q(\ell)\) are disjoint, but several vectors can give the same \(k(\ell)\). We choose the jump rates so that on each interval \(\psi\) is close to \(-2\pi i k(\ell)\). When the last nonzero digit nearly cancels the earlier digits in \(k(\ell)\), the penultimate sinc factor is evaluated near a nonzero integer. This bounds the contribution of these intervals to \(E_1(\nu)\). At \(\lambda=b_n\to\infty\), a family of intervals with \(|k(\ell)|\le b_n/2\) has squared Fourier mass at least \(c b_n\). On this family the resolvent multiplier is at least \(c'/b_n\), giving the required positive lower bound.

In Section~\ref{sec:criterion} we prove the necessary energy condition. Sections~\ref{sec:process} and~\ref{sec:measure} give the constructions of \(X\) and \(\nu\), respectively. In Section~\ref{sec:energies} we prove \(E_1(\nu)<\infty\) and \(\lim_{\lambda\to\infty}E_\lambda(\nu)>1/220\) in the normalization of \eqref{eq:energy}. These estimates give Theorem~\ref{thm:main} and Corollary~\ref{cor:reflection}. In Section~\ref{sec:scope} we study the singularity of \(\nu\), the capacity of semipolar sets, and the small jumps of \(X\).

\section{A necessary Fourier-energy condition}\label{sec:criterion}
Let \(\mu\) be a finite positive measure on \(\R\). We denote its Fourier transform by
\(\widehat\mu(\xi)=\int e^{i\xi x}\mu(dx)\). For \(\lambda>0\), put
\begin{equation}\label{eq:energy}
 K_\lambda(\xi)=\operatorname{Re}\frac1{\lambda+\psi(\xi)}
   =\frac{\lambda+\operatorname{Re}\psi(\xi)}{|\lambda+\psi(\xi)|^2},
 \qquad E_\lambda(\mu)=\int_{\R}K_\lambda(\xi)|\widehat\mu(\xi)|^2\,d\xi .
\end{equation}
As in Kanda \cite[p.~63]{Kanda91}, we use Lebesgue measure \(d\xi\) in the energy integral.

For Borel right processes with an excessive measure, Fitzsimmons \cite{Fitz90} related the corresponding form of \(\HH\) to two equivalent principles, the bounded maximum principle and positive definiteness of the energy of measures with bounded potential. For Lévy processes we shall use the following consequence of \(\HH\) for measures of finite \(1\)-energy.

\begin{proposition}\label{prop:energy}
Let \(X\) be a conservative real Lévy process with Lebesgue resolvent densities. If \(X\) satisfies \(\HH\), then \(E_\lambda(\mu)\to0\) as \(\lambda\to\infty\) for every finite positive measure \(\mu\) with \(E_1(\mu)<\infty\).
\end{proposition}

Proposition~\ref{prop:energy} is the necessary part of the criterion of Hu, Sun and Zhang \cite[Theorem~5.1, (5.37)]{HSZ}, also stated by Hu and Sun \cite[Proposition~2.1]{HS16}. We derive it from Rao and Blumenthal--Getoor, keeping track of positivity and allowing \(\mu\) to be singular.

\begin{proof}
For \(\alpha>0\), the \(\alpha\)-resolvent kernel of \(X\) is
\[
 U^\alpha(x,B)=\int_0^\infty e^{-\alpha t}\Prob^x(X_t\in B)\,dt
 \qquad (x\in\R,\ B\subset\R\ \text{Borel}).
\]
For a nonnegative Borel function \(f\), write \(U^\alpha f(x)=\int f(y)\,U^\alpha(x,dy)\). Let \(u^\alpha\) be a Lebesgue density of \(U^\alpha(0,\cdot)\). Spatial homogeneity gives \(U^\alpha(x,dy)=u^\alpha(y-x)\,dy\), and the density for the dual process started at \(x\) is \(y\mapsto u^\alpha(x-y)\). Since \(\|u^\alpha\|_1=1/\alpha\) and translations are continuous in \(L^1\), both resolvents map bounded Borel functions to continuous functions. It follows that every \(1\)-excessive function \(f\) is lower semicontinuous. Indeed, \(f=\sup_{j\ge1}jU^{j+1}f\) and \(U^{j+1}f=\sup_{m\ge1}U^{j+1}(f\wedge m)\). Hawkes \cite[Theorem~2.1]{Hawkes} proved that lower semicontinuity of all \(1\)-excessive functions is equivalent to the existence of Lebesgue resolvent densities.

Since \(\mu\) may be singular, we take the canonical excessive version of \(u^1\) specified by Rao \cite[p.~622]{Rao}. Duality with respect to Lebesgue measure and the continuity just proved give the hypotheses of Blumenthal--Getoor \cite[Chapter~VI, §§2, 4]{BG} at positive order. To apply their regularity theorem at order one, let \(\tau\) be an independent exponential time of rate one and kill \(X\) at \(\tau\). Killing preserves thinness because \(\tau>0\) almost surely, and preserves polarity since \(\Prob^x(T_B<\tau)=\E^x[e^{-T_B}\1_{\{T_B<\infty\}}]\).

Now let \(V(x)=\int u^1(y-x)\mu(dy)\). This canonical \(1\)-potential is \(1\)-excessive. Since \(\mu\) is positive, Tonelli's theorem gives
\[
               \int_{\R}V(x)\,dx=\mu(\R)\int_{\R}u^1(z)\,dz=\mu(\R).
\]
In particular, \(V\) is locally integrable, and \(\{V=\infty\}\) is polar by Blumenthal--Getoor \cite[Chapter~VI, Proposition~(2.3), p.~266]{BG}. If \(X\) satisfies \(\HH\), so does the killed process. Blumenthal--Getoor \cite[Chapter~VI, Theorem~(4.9), p.~288]{BG} then gives regularity of \(V\) for this process. On each finite time interval, \(V(X_t)\) is almost surely continuous at every continuity time of \(X\). Indeed, the independent killing time has positive probability of exceeding the interval. For a finite positive measure \(\mu\) of finite \(1\)-energy, Rao's Theorem~1 \cite[p.~622]{Rao} identifies this regularity with \(\lim_{\lambda\to\infty}E_\lambda(\mu)=0\). With \(\xi=2\pi z\), our energy is \(2\pi\) times Rao's one-dimensional integral.
\end{proof}

\section{A smooth Lévy measure with prescribed exponent values}\label{sec:process}
Throughout this paper, \(C\) and \(c\) denote positive constants independent of the digit vector and of \(\lambda\). They may change from line to line. For \(j\ge1\), put
\begin{equation}\label{eq:scales}
 m_j=2^{16j},\quad L_j=2^{20j},\quad
 b_j=2^{8j(j-1)},\quad q_j=2^{16j^3}.
\end{equation}
Then \(b_1=1\), \(b_{j+1}=m_jb_j\), and \(q_j\mid q_{j+1}\). For finitely supported integer vectors with \(|\ell_j|<L_j\), define
\begin{equation}\label{eq:Qk}
 Q(\ell)=\sum_jq_j\ell_j,\qquad k(\ell)=\sum_jb_j\ell_j,\qquad
 I_\ell=[2\pi Q(\ell)-1,\,2\pi Q(\ell)+1].
\end{equation}
Put \(B_j=\sum_{i\le j}L_iq_i\), \(T_j=\sum_{i\le j}L_ib_i\), and \(B_0=T_0=0\). In each sum a term is at least twice the preceding term. Hence \(B_j\le2L_jq_j\) and \(T_j\le2L_jb_j\). Also \(q_{j+1}/q_j=2^{48j^2+48j+16}>4L_j\), so \(2B_j<q_{j+1}\).

We identify vectors up to trailing zeros. If two vectors differ last at index \(j\), their values of \(Q\) differ in absolute value by at least \(q_j-2B_{j-1}>0\). The centers in \eqref{eq:Qk} are therefore distinct multiples of \(2\pi\), and the intervals \(I_\ell\) are disjoint.

\subsection{Jump sizes and rates}
Write \(d_j=b_j/q_j\), \(x_j=1/q_{j+1}\), and set
\[
            A_j=q_{j+1}(d_j-d_{j+1}),\qquad
            \Pi_a=\sum_{j\ge1} A_j\delta_{x_j}.
\]
The sequence \(d_j\) decreases strictly to zero. Thus \(A_j>0\), and summation of \(A_jx_j=d_j-d_{j+1}\) gives \(\sum_j A_jx_j=d_1\). The corresponding exponent with zero drift is \(\psi_a(\xi)=\sum_jA_j(1-e^{i\xi x_j})\).

\begin{lemma}\label{lem:atomic}
There is a constant \(C_0<\infty\) such that
\(\left|\psi_a(2\pi Q(\ell))+2\pi i k(\ell)\right|\le C_0\)
for every digit vector \(\ell\).
\end{lemma}
\begin{proof}
Put \(Q_{\le j}=\sum_{i\le j}q_i\ell_i\). At the \(j\)-th atom the digits of index \(i\ge j+1\) contribute multiples of \(2\pi\) to the phase. The linear terms from the remaining digits sum as follows.
\[
 \sum_j \frac{A_j}{q_{j+1}}Q_{\le j}
    =\sum_iq_i\ell_i\sum_{j\ge i}(d_j-d_{j+1})
    =\sum_i b_i\ell_i .
\]
Since \(|1-e^{iv}+iv|\le v^2/2\) and \(|Q_{\le j}|\le B_j\), the sum of the absolute Taylor remainders is at most
\[
 2\pi^2\sum_j\frac{d_j B_j^2}{q_{j+1}}
 \le 8\pi^2\sum_j b_jL_j^2\frac{q_j}{q_{j+1}}
 =8\pi^2\sum_{j\ge1}2^{-40j^2-16j-16}<\infty .
\]
\end{proof}

\subsection{Smoothing and resolvent densities}
Fix a nonnegative \(C^\infty\) probability density \(\varphi\) compactly supported in \((0,1)\). For \(x>0\), set
\begin{align}
 \epsilon_j&=\min\{x_j/4,\exp[-2^j(1+A_j)]\},\notag\\
 v(x)&=\frac{e^{-x}}{x}\log(1+1/x),\qquad
 \Pi(dx)=\left[v(x)+\sum_{j\ge1}\frac{A_j}{\epsilon_j}
                    \varphi\!\left(\frac{x-x_j}{\epsilon_j}\right)\right]dx .
 \label{eq:levy}
\end{align}
The bumps are locally finite on \((0,\infty)\). Their total first moment is at most \(5d_1/4\), since the \(j\)-th bump is supported between \(x_j\) and \(5x_j/4\). The function \(v\) has infinite integral near zero and finite first moment on \((0,\infty)\). Thus \(\Pi\) in \eqref{eq:levy} has infinite mass, finite first moment, and a strictly positive smooth density. Let \(X\) be the subordinator with Lévy measure \(\Pi\), zero deterministic drift, and no killing. Write \(\psi=\psi_s+\psi_v\), where \(\psi_s\) is the contribution of the bumps and \(\psi_v\) that of \(v\).

\begin{proposition}\label{prop:windows}
For each \(\ell\), let \(n\) be its last nonzero index, with \(n=0\) for the zero vector. Then
\begin{equation}\label{eq:window}
             \sup_{\xi\in I_\ell}|\psi(\xi)+2\pi i k(\ell)|
                    \le C(1+n)^6 .
\end{equation}
Moreover, \(X\) has bounded smooth transition densities at all positive times and Lebesgue densities for all positive-order resolvents.
\end{proposition}
\begin{proof}
Put \(z=|\xi|\). Replacing the \(j\)-th atom by a smooth density changes the exponent by at most \(2A_j\min(1,\epsilon_j z)\). By concavity of the logarithm,
\(\min(1,z/R)\log(1+R)\le\log(1+z)\) for \(R>0\). Since
\(\sum_j A_j/\log(1+1/\epsilon_j)\le\sum_j2^{-j}=1\),
\[
                   |\psi_s(\xi)-\psi_a(\xi)|\le 2\log(1+z).
\]
The finite first moment of \(\Pi_a\) also gives \(\left|\psi_a(\xi+\eta)-\psi_a(\xi)\right|\le d_1|\eta|\). To estimate \(\psi_v\) for \(z\ge2\), split its integral at \(1/z\) and \(1\). Using \(|1-e^{i\xi x}|\le\min(2,zx)\), we bound the three parts by \(C(1+\log z)\), \(C(1+\log^2 z)\), and a constant, respectively. Now \(|Q(\ell)|\le B_n\) and \(\log(e+B_n)=O((1+n)^3)\). Combining these estimates with Lemma~\ref{lem:atomic} gives \eqref{eq:window}.

To obtain the densities, take \(z\) large. On \(1/z\le x\le1/\sqrt z\), we have \(e^{-x}\log(1+1/x)\ge c\log z\). Since \(1-\cos(\xi x)\ge0\), it follows that
\[
 \operatorname{Re}\psi(\xi)\ge\operatorname{Re}\psi_v(\xi)
     \ge c\log z\int_1^{\sqrt z}\frac{1-\cos u}{u}\,du
     \ge c'\log^2 z .
\]
For the last inequality, integration by parts shows that \(\int_1^R\cos u\,du/u\) is bounded uniformly in \(R\). Thus \(|\xi|^p e^{-t\operatorname{Re}\psi(\xi)}\) is integrable for every \(t>0\) and every integer \(p\ge0\). By Fourier inversion, \(X_t\) has a density \(p_t\) with bounded continuous derivatives of all orders. On a compact time interval in \((0,\infty)\), the bound at its left endpoint gives joint continuity of \((t,y)\mapsto p_t(y)\) by dominated convergence. The resolvent from zero therefore has density \(u^\lambda(y)=\int_0^\infty e^{-\lambda t}p_t(y)\,dt\) for Lebesgue-almost every \(y\).
\end{proof}

\section{A positive measure with prescribed Fourier weights}\label{sec:measure}
We construct a probability measure \(\nu\) on \(\R\) and compute \(\int_{I_\ell}|\widehat\nu(\xi)|^2\,d\xi\) for each \(\ell\). Write \(\sinc(u)=\sin(\pi u)/(\pi u)\), with \(\sinc(0)=1\). On \(\R/\Z\) with normalized Lebesgue measure, let \(f_j\) be the convolution of \(m_j\1_{[-1/(2m_j),\,1/(2m_j)]}\) with the Fejér kernel whose Fourier multiplier is \((1-|s|/L_j)_+\). Then \(f_j\) is a nonnegative trigonometric polynomial of mean one. Its Fourier coefficients are
\begin{equation}\label{eq:coeff}
           c_j(s)=(1-|s|/L_j)_+\sinc(s/m_j),\qquad s\in\Z .
\end{equation}

\begin{lemma}\label{lem:coeff}
Let \(S_j=\sum_{s\in\Z}|c_j(s)|^2\). For each residue \(r\bmod m_j\),
\begin{equation}\label{eq:resdigit}
  \sum_{s\equiv r\ ({\rm mod}\ m_j)}|c_j(s)|^2\le1,\qquad S_j\le m_j.
\end{equation}
With \(P_*=\frac49(1-\frac{2}{3\pi^2})\) and \(D_*=\frac4{\pi^2}(\frac{63}{64})^2\), one has
\begin{equation}\label{eq:coeflow}
 \prod_{j=1}^N S_j\ \ge P_* b_{N+1},\qquad
 \sum_{|s|\le m_j/4}|c_j(s)|^2\ \ge D_*m_j .
\end{equation}
\end{lemma}
\begin{proof}
Fix \(r\in\{0,\ldots,m_j-1\}\) and put \(a=r/m_j\). In the orthonormal basis \(u\mapsto e^{2\pi i k u}\) of \(L^2([-1/2,1/2])\), the \(k\)-th Fourier coefficient of \(g(u)=e^{-2\pi i a u}\) is
\[
        \int_{-1/2}^{1/2}g(u)e^{-2\pi i k u}\,du=\sinc(k+a).
\]
Since \(|g|=1\) on an interval of length one, Parseval's identity gives \(\sum_{k\in\Z}\sinc(k+a)^2=1\). On writing \(s=r+km_j\), we see that \(\sum_{s\equiv r\bmod m_j}\sinc(s/m_j)^2=1\). The Fejér factors in \eqref{eq:coeff} have modulus at most one, so the first bound in \eqref{eq:resdigit} follows. Summing over the \(m_j\) residues gives \(S_j\le m_j\) and also gives \(\sum_s\sinc(s/m_j)^2=m_j\) for the unweighted sinc factors.

To bound \(S_j\) from below, observe that the sum of \(\sinc(s/m_j)^2\) over \(|s|>m_j4^j\) is at most \(2m_j4^{-j}/\pi^2\), by \(\sum_{s>M}s^{-2}\le1/M\) for integral \(M\). For \(|s|\le m_j4^j\), the Fejér multiplier is at least \(1-4^{-j}\). It follows that
\[
 S_j/m_j\ge(1-4^{-j})^2(1-2\pi^{-2}4^{-j}).
\]
Multiplying these inequalities and using \(\prod_i(1-a_i)\ge1-\sum_i a_i\) for \(0\le a_i\le1\), we obtain the first bound in \eqref{eq:coeflow}, since \(\sum_{j\ge1}4^{-j}=1/3\) and \(\prod_{j\le N}m_j=b_{N+1}\). For the second bound, observe that \(|s|\le m_j/4\) implies that the Fejér multiplier is at least \(63/64\) and \(\sinc(s/m_j)\ge 2\sqrt2/\pi\). There are at least \(m_j/2\) such integers \(s\).
\end{proof}

We now use the polynomials \(f_j\) to construct \(\nu\) on \(\R\). For Riesz products on the circle, see Peyrière \cite{Peyriere}. Put \(h(x)=(1-\cos x)/(\pi x^2)\), with its value at zero defined by continuity. Then \(h\) is a probability density with Fourier transform \(H(\eta)=(1-|\eta|)_+\). We claim that the measures below have a weak limit, which we denote by \(\nu\).
\begin{equation}\label{eq:posprod}
     \nu_N(dx)=h(x)\prod_{j=1}^N f_j(q_jx)\,dx,
     \qquad \nu_N\Longrightarrow\nu \quad (N\to\infty).
\end{equation}
Each \(\nu_N\) is positive. Put \(a(\ell)=\prod_j c_j(\ell_j)\) and \(p(\ell)=|a(\ell)|^2\). The products have only finitely many factors different from one, since \(c_j(0)=1\). Expanding the product in \eqref{eq:posprod}, we get
\[
       \widehat{\nu_N}(\xi)=
       \sum_{\ell:\,\ell_j=0\ (j>N)} a(\ell)H\bigl(\xi-2\pi Q(\ell)\bigr).
\]
Here we have used the evenness of \(c_j\) to replace \(\ell\) by \(-\ell\). At \(\xi=0\) only the zero vector contributes, so \(\nu_N\) has mass one. If the last nonzero index of \(\ell\) is \(n\), then \(|Q(\ell)|\ge q_n-B_{n-1}\to\infty\) as \(n\to\infty\). Since \(H\) is supported on \([-1,1]\), only finitely many translates of \(H\) can contribute on any given compact interval. Thus \(\widehat{\nu_N}\) agrees there with a fixed finite sum for all sufficiently large \(N\). Its limit is continuous at zero. Lévy's continuity theorem now gives \eqref{eq:posprod}, with \(\nu\) a probability measure.

By disjointness of the intervals, only the term indexed by \(\ell\) contributes on \(I_\ell\). Thus
\begin{equation}\label{eq:witness}
       |\widehat\nu(2\pi Q(\ell)+\eta)|^2=p(\ell)H(\eta)^2
              \quad (|\eta|\le1).
\end{equation}
The transform vanishes off the union of the intervals \(I_\ell\), and \(\int_{-1}^1 H(\eta)^2\,d\eta=2/3\).

\section{The two energy estimates}\label{sec:energies}
We now estimate \(E_\lambda(\nu)\) for the subordinator \(X\) of Section~\ref{sec:process} and the weak limit \(\nu\) in \eqref{eq:posprod}. By \eqref{eq:witness}, the integral of \(|\widehat\nu|^2\) over \(I_\ell\) equals \(2p(\ell)/3\).

\subsection{Control of cancellations at parameter one}
Since several intervals may give the same \(k(\ell)\), for \(n\ge1\) and \(k\in\Z\) let \(w_n(k)\) be the sum of \(p(\ell)\) over vectors with last nonzero index \(n\) and \(k(\ell)=k\). We need a sharper bound on this sum when \(|k|\) is small.

\begin{lemma}\label{lem:carry}
For \(n\ge1\) and each residue \(r\bmod b_{n+1}\),
\begin{equation}\label{eq:prefix}
 \sum_{\substack{|\ell_j|<L_j,\ 1\le j\le n\\
               \sum_{j\le n} b_j\ell_j\equiv r\ ({\rm mod}\ b_{n+1})}}
            \prod_{j\le n}|c_j(\ell_j)|^2\le1 .
\end{equation}
In particular \(w_n(k)\le1\). If \(J_n=2^n\) and
\(\delta_n=(J_n+T_{n-2})/b_n\) for \(n\ge2\), then, for every \(n\ge5\),
\begin{equation}\label{eq:cancel}
     \sup_{|k|\le J_n}w_n(k)\le (4\pi^2/3)\delta_n^2,
       \qquad 0\le\delta_n\le 2^{1-10n}.
\end{equation}
\end{lemma}
\begin{proof}
Fix a representative of \(r\). If the first \(j-1\) digits extend to a vector in \eqref{eq:prefix} and \(a=\sum_{i<j}b_i\ell_i\), then \(b_j\) divides \(r-a\). Reducing the congruence modulo \(b_{j+1}=b_jm_j\), we obtain
\[
                      \ell_j\equiv (r-a)/b_j\pmod{m_j}.
\]
By \eqref{eq:resdigit}, the sum of the squared coefficients over the possible values of \(\ell_j\) is at most one. Thus extending by one digit can only decrease the total weight. Starting with the empty prefix of weight one gives \eqref{eq:prefix}. Vectors with a fixed value \(k(\ell)=k\) belong to one residue class modulo \(b_{n+1}\), so \(w_n(k)\le1\).

For \(n\ge3\), \eqref{eq:scales} gives
\[
        T_{n-2}/b_n\le 2L_{n-2}b_{n-2}/b_n=2^{9-12n},
        \qquad J_n/b_n=2^{n-8n(n-1)}.
\]
For \(n\ge5\) the two exponents \(9-12n\) and \(n-8n(n-1)\) are at most \(-10n\), giving \(\delta_n\le2^{1-10n}\le1/2\). Fix such an \(n\) and an integer \(k\) with \(|k|\le J_n\). Suppose now that the digits through \(n-2\) are specified, with \(a=\sum_{j\le n-2}b_j\ell_j\). To reach \(k\) we must have \(a\equiv k\bmod b_{n-1}\). Once the last digit \(l=\ell_n\ne0\) is chosen, the preceding digit must satisfy
\[
       \frac{\ell_{n-1}}{m_{n-1}}=u-l,\qquad u=(k-a)/b_n,\qquad |u|\le\delta_n .
\]
Since \(l\) is a nonzero integer and \(|u|\le1/2\), we have \(|\sin(\pi(u-l))|\le\pi|u|\) and \(|u-l|\ge |l|/2\). Consequently \(|c_{n-1}(\ell_{n-1})|\le|\sinc(u-l)|\le 2\delta_n/|l|\).
Since the last coefficient has modulus at most one, the sum of the squared products of the last two coefficients over all completions is at most \(4\delta_n^2\sum_{l\ne0}l^{-2}=(4\pi^2/3)\delta_n^2\). By \eqref{eq:prefix} the prefixes with \(a\equiv k\bmod b_{n-1}\) have total squared weight at most one. This proves \eqref{eq:cancel}.
\end{proof}

\begin{proposition}\label{prop:finite}
The probability measure \(\nu\) in \eqref{eq:posprod} satisfies \(E_1(\nu)<\infty\).
\end{proposition}
\begin{proof}
We have \(K_1\le1\). Consider \(I_\ell\) of last nonzero index \(n\). If \(|k(\ell)|>J_n=2^n\) and \(n\) is sufficiently large, \eqref{eq:window} gives both \(1+\operatorname{Re}\psi\le C(1+n)^6\) and \(|\operatorname{Im}\psi|\ge\pi|k(\ell)|\) on this interval. We may then use the sharper bound \(K_1\le C(1+n)^6/k(\ell)^2\). Grouping the intervals by \(k\) and using \(\int_{-1}^1H(\eta)^2\,d\eta=2/3\), we bound the contribution for each sufficiently large \(n\) by a constant times
\[
  \sum_{|k|\le J_n}w_n(k)
    +(1+n)^6\sum_{|k|>J_n}\frac{w_n(k)}{k^2}
   \le C\bigl(2^n\delta_n^2+(1+n)^6 2^{-n}\bigr),
\]
where we used \eqref{eq:witness} and Lemma~\ref{lem:carry}. The bound on \(\delta_n\) makes the right side summable in \(n\). The zero vector and the remaining \(n\) give only finitely many bounded integrals.
\end{proof}

\subsection{The limiting energy and the proof of Theorem~\ref{thm:main}}
\begin{proposition}\label{prop:lower}
For the measure \(\nu\) of Proposition~\ref{prop:finite}, in the normalization of \eqref{eq:energy},
\begin{equation}\label{eq:lower}
  \lim_{\lambda\to\infty} E_\lambda(\nu)
    \ \ge\ \frac{2P_*D_*}{3[4+(\pi+1)^2]}\ >\ \frac1{220}.
\end{equation}
\end{proposition}
\begin{proof}
Take \(\lambda=b_n\). Allow all digits through \(n-2\), require \(|\ell_{n-1}|\le m_{n-1}/4\), and set \(\ell_j=0\) for \(j\ge n\). For all sufficiently large \(n\), each such vector satisfies \(|k(\ell)|\le T_{n-2}+b_n/4\le b_n/2\). Since also \(C(1+n)^6\le b_n\), it follows from \eqref{eq:window} that
\[
     0\le\operatorname{Re}\psi\le b_n,\qquad
     |\operatorname{Im}\psi|\le(\pi+1)b_n,\qquad
     K_{b_n}\ge \frac{1}{[4+(\pi+1)^2]b_n}
\]
on these intervals. By \eqref{eq:coeflow} the sum of their weights is at least \(P_*b_{n-1}D_*m_{n-1}=P_*D_*b_n\). Integrating \eqref{eq:witness} gives the lower bound in \eqref{eq:lower} for \(\liminf_n E_{b_n}(\nu)\).

To pass to the full limit we use monotonicity in \(\lambda\). Let \(P_t\) be the law of \(X_t\) under \(\Prob^0\) and \(g_\epsilon\) the Gaussian density with Fourier transform \(e^{-\epsilon\xi^2}\), \(\epsilon>0\). For a finite positive measure \(\mu\) on \(\R\), put \(\widetilde\mu(B)=\mu(-B)\). Fourier inversion gives
\begin{equation}\label{eq:monotone}
 \frac{1}{2\pi}\int_{\R}e^{-\epsilon\xi^2}K_\lambda(\xi)
                        |\widehat\mu(\xi)|^2\,d\xi
   =\int_0^\infty e^{-\lambda t}
             \int_{\R}g_\epsilon(y)(P_t*\mu*\widetilde\mu)(dy)\,dt .
\end{equation}
Indeed, write \((\lambda+\psi(\xi))^{-1}=\int_0^\infty e^{-t(\lambda+\psi(\xi))}\,dt\). Fubini's theorem applies since the integrand in \(t,\xi\) is bounded in modulus by the integrable function \(\mu(\R)^2e^{-\lambda t-\epsilon\xi^2}\). The imaginary part integrates to zero by symmetry in \(\xi\). Positivity of \(g_\epsilon\) and of the convolution measure makes the right side of \eqref{eq:monotone} nonincreasing in \(\lambda\). Letting \(\epsilon\downarrow0\) by monotone convergence gives this property for \(E_\lambda(\mu)\).

For \(\mu=\nu\), Proposition~\ref{prop:finite} gives \(E_1(\nu)<\infty\), so the limit exists and equals the limit along \(b_n\). The last inequality in \eqref{eq:lower} follows from \(P_*>2/5\), \(D_*>3/8\), and \(4+(\pi+1)^2<22\).
\end{proof}

\begin{proof}[Proof of Theorem~\ref{thm:main}]
We chose \(X\) with zero deterministic drift. Its Lévy measure \eqref{eq:levy} has infinite mass, finite first moment, and a strictly positive smooth density. Proposition~\ref{prop:windows} gives the required densities. If \(X\) satisfied \(\HH\), Proposition~\ref{prop:energy} would give \(E_\lambda(\nu)\to0\), since the probability measure \(\nu\) of \eqref{eq:posprod} has finite \(1\)-energy by Proposition~\ref{prop:finite}. This contradicts \eqref{eq:lower}.
\end{proof}

\begin{proof}[Proof of Corollary~\ref{cor:reflection}]
Fix \(r>1\), let \(\varepsilon=(r-1)/(r+1)\), and let \(X'\) be an independent copy of \(X\). Set
\[
        Y_t=X_{(1+\varepsilon)t/2}-X'_{(1-\varepsilon)t/2}.
\]
Both summands have finite variation and equal the sums of their jumps. Writing \(j\) for the Lévy density of \(X\), we have \(j_r(x)=(1+\varepsilon)j(x)/2\) and \(j_r(-x)=(1-\varepsilon)j(x)/2\) for \(x>0\). This gives the density ratio \(r\) and infinite mass on each half-line.

By independence, \(\psi_Y=\operatorname{Re}\psi+i\varepsilon\operatorname{Im}\psi\). Its real part is \(\operatorname{Re}\psi\), so the Fourier argument of Proposition~\ref{prop:windows} applies to \(Y\). Put \(a=\lambda+\operatorname{Re}\psi(\xi)>0\) and \(b=\operatorname{Im}\psi(\xi)\). Then
\[
  K_\lambda(\xi)=\frac{a}{a^2+b^2}
       \ \le\ K^Y_\lambda(\xi)=\frac{a}{a^2+\varepsilon^2b^2}
       \ \le\ \varepsilon^{-2}K_\lambda(\xi).
\]
By the upper bound, \(E^Y_1(\nu)<\infty\). The lower bound and \eqref{eq:lower} give \(\liminf_{\lambda\to\infty}E^Y_\lambda(\nu)>1/220\). Applying Proposition~\ref{prop:energy} to \(Y\) shows that it fails \(\HH\).
\end{proof}

\section{Properties of the counterexamples}\label{sec:scope}
\subsection{The test measure and capacity}
\begin{proposition}\label{prop:sing}
The probability measure \(\nu\) obtained as the weak limit of \(h(x)\prod_{j=1}^N f_j(q_jx)\,dx\) in \eqref{eq:posprod} is singular continuous.
\end{proposition}
\begin{proof}
The expansion in Section~\ref{sec:measure} gives \(\widehat\nu(2\pi q_j)=c_j(1)\to1\). By the Riemann--Lebesgue lemma the transform of the absolutely continuous part tends to zero. Thus the transform of the singular part tends to one along \(2\pi q_j\). Its modulus is bounded by the mass of that part, so this mass is one.

To exclude atoms, fix \(R>0\) and write \(|\widehat\nu(\xi)|^2=\iint_{\R^2}e^{i\xi(x-y)}\,\nu(dx)\nu(dy)\). The exponential has modulus one and \(\nu\) is a probability measure, so its absolute integral over \([-R,R]\times\R^2\) against \(d\xi\,\nu(dx)\nu(dy)\) is \(2R\). By Fubini's theorem we may integrate first in \(\xi\), obtaining
\[
 M(R):=\frac{1}{2R}\int_{-R}^{R}|\widehat\nu(\xi)|^2\,d\xi
   =\iint_{\R^2}\frac{\sin(R(x-y))}{R(x-y)}\,\nu(dx)\nu(dy).
\]
Give the quotient the value one for \(x=y\). It has modulus at most one and tends to zero for \(x\ne y\). Dominated convergence gives \(\lim_{R\to\infty}M(R)=(\nu\otimes\nu)(\{(x,y):x=y\})=\sum_x\nu(\{x\})^2\).

To evaluate this limit, take \(R_n=\pi q_{n+1}\). An interval of last index \(j\) has center of modulus at least \(2\pi(q_j-B_{j-1})\). Since \(B_{j-1}/q_j\to0\), only intervals of index at most \(n\) meet \([-R_n,R_n]\) for large \(n\). Using \eqref{eq:witness} and \(\int_{-1}^1 H(\eta)^2\,d\eta=2/3\), we obtain \(M(R_n)\le(3R_n)^{-1}\prod_{j\le n}S_j\le b_{n+1}/(3R_n)\to0\). Hence \(\sum_x\nu(\{x\})^2=0\), as required.
\end{proof}

Since \(X\) has transition densities, Kanda \cite[Lemma~2.6]{Kanda91} gives \(\lim_{\lambda\to\infty}E_\lambda(\mu)=0\) for every finite positive measure \(\mu\) of finite \(1\)-energy charging no semipolar set. By Propositions~\ref{prop:finite} and~\ref{prop:lower}, \(\nu\) charges a Borel semipolar set. By inner regularity we can choose a compact subset \(K\) of this set with \(\nu(K)>0\).

Put \(\mu=\nu|_K\). Positivity gives \(P_t*\mu*\widetilde\mu\le P_t*\nu*\widetilde\nu\). Applying \eqref{eq:monotone} with \(\lambda=1\) and letting \(\epsilon\downarrow0\), we obtain \(E_1(\mu)\le E_1(\nu)<\infty\). Rao's energy--capacity inequality \cite{Rao87}, as stated in \cite[Lemma~2.2]{Kanda91}, gives \(K\) positive \(1\)-capacity. Thus \(K\) is nonpolar and uncountable, since singletons are polar for a driftless subordinator of infinite activity by Kesten's point-hitting theorem \cite{Kesten} (see Bretagnolle \cite[Theorem~8]{Bretagnolle}).

Since \(X\) has bounded continuous transition densities and fails \(\HH\), Kanda's theorem \cite[Theorem~1]{Kanda78} gives a nonpolar compact set whose \(\lambda\)-capacities stay bounded as \(\lambda\to\infty\). By Fitzsimmons and Kanda \cite{FK92}, the capacity of \(X\) fails Choquet's dichotomy. Thus there is a compact set \(F\) containing no two disjoint subsets that both have the same capacity as \(F\).

\subsection{Small jumps and asymmetry}
Let \(j=d\Pi/dx\) on \((0,\infty)\). The Blumenthal--Getoor index \cite{BG61}, \(\inf\{\gamma>0:\int_0^1 x^\gamma\,\Pi(dx)<\infty\}\), is zero. Indeed, fix \(\gamma>0\). The function \(x^\gamma v(x)\) is integrable at zero. The contribution of the bumps is at most \((5/4)^\gamma\sum_jA_jx_j^\gamma<\infty\), since \(A_j\le q_{j+1}b_j/q_j\) gives \(\log_2(A_jx_j^\gamma)\le-16\gamma(j+1)^3+O(j^2)\). A lower bound \(j(x)\ge c x^{-1-\alpha}\) near zero with \(\alpha>0\), as in Hu and Sun's type-\((\alpha,\beta)\) class \cite[Definition~4.1]{HS16}, would give \(\int_0^1 x^\alpha\,\Pi(dx)=\infty\).

Put \(A=1+\operatorname{Re}\psi\) and \(\psi_\varepsilon=\operatorname{Re}\psi+i\varepsilon\operatorname{Im}\psi\). This gives the exponent of \(X\) at \(\varepsilon=1\) and of \(Y\) at \(\varepsilon=(r-1)/(r+1)\). With Lebesgue resolvent densities, Rao \cite{Rao77} showed that the Kanda--Forst bound \cite{Forst,Kanda}, here \(|\operatorname{Im}\psi_\varepsilon|\le C A\), implies \(\HH\). Take \(\xi_n=2\pi q_n\), corresponding to the vector whose only nonzero digit is \(\ell_n=1\). By \eqref{eq:window}, \(A(\xi_n)\le a_n:=C(1+n)^6\) and \(|\operatorname{Im}\psi(\xi_n)|\ge c b_n\) for all sufficiently large \(n\). Thus \(|\operatorname{Im}\psi_\varepsilon(\xi_n)|/A(\xi_n)\ge c\varepsilon b_n/(1+n)^6\to\infty\) for every \(0<\varepsilon\le1\).

Rao's more general condition \cite[Theorem~2]{Rao} requires an increasing positive function \(f\) such that \(|1+\psi_\varepsilon|\le A f(A)\) and \(\int_1^\infty du/(u f(u))=\infty\). The estimate at \(\xi_n\) and monotonicity of \(f\) give \(f(a_n)\ge c\varepsilon b_n/a_n\). Consequently,
\[
       \int_{a_n}^{a_{n+1}}\frac{du}{u f(u)}
            \le \frac{\log(a_{n+1}/a_n)}{f(a_n)}
            \le C_\varepsilon\frac{(1+n)^5}{b_n}.
\]
For each fixed \(0<\varepsilon\le1\), the right side is summable in \(n\). Hence \(\int_{a_N}^\infty du/(u f(u))<\infty\) for all sufficiently large \(N\), which contradicts the divergence required in Rao's condition.

At \(r=1\) the process is symmetric with bounded continuous transition densities. Since its exponent \(\psi_0=\operatorname{Re}\psi\) is real, \(\HH\) follows from the Kanda--Forst theorem \cite{Forst,Kanda}. Denote its Lévy measure by \(\Pi_{\mathrm{sym}}(dx)=\tfrac12j(|x|)\,dx\). For \(r>1\), the Lévy measure of \(Y\) is \(g_\varepsilon\Pi_{\mathrm{sym}}\), where \(g_\varepsilon(x)=1+\varepsilon\operatorname{sgn}(x)\) for \(x\ne0\). Local absolute continuity with respect to the symmetric law would require a finite Hellinger integral by Jacod and Shiryaev \cite[Chapter~IV, Theorem~4.39(c)]{JS}, in the form stated in \cite[Theorem~4.5]{HSW}. Already on \((0,1)\) this integral is infinite, since
\[
       \int_{(0,1)}\bigl(\sqrt{g_\varepsilon(x)}-1\bigr)^2\,\Pi_{\mathrm{sym}}(dx)
          =(\sqrt{1+\varepsilon}-1)^2\,\Pi_{\mathrm{sym}}((0,1))=\infty
         \qquad (0<\varepsilon<1).
\]
Thus for every \(r>1\) the Hellinger hypothesis in Hu, Sun and Wang \cite[Corollary~4.8]{HSW} also fails.

\section*{Statement on AI use}
Wei Sun initiated this research with OpenAI's ChatGPT (Alex) to revisit the subordinator question he had posed with Ze-Chun Hu \cite[§5, Question~5]{Survey}. Sun chose to focus on driftless subordinators with infinite Lévy measure and Lebesgue resolvent densities and proposed examining the arguments of Kanda and Rao. The Fourier-energy criterion used here comes from his earlier work with Hu and Jing Zhang \cite[Theorem~5.1]{HSZ}. Sun asked that its necessary implication be derived directly from Rao and Blumenthal--Getoor. Alex derived the two-sided examples and checked the energy criterion against the original sources. Three separate AI reviews examined the digit estimates, the Lévy-process construction and the limiting-energy bound. In revising the paper, Sun clarified how the two pure-jump questions relate to Getoor's historical conjecture.

Sun set the scope of the Lean verification. For a fixed smoothing profile in \eqref{eq:levy}, Alex formalized Lemmas~\ref{lem:atomic}, \ref{lem:coeff} and~\ref{lem:carry} and Propositions~\ref{prop:windows}, \ref{prop:finite}, \ref{prop:lower} and~\ref{prop:sing} in Lean~4 with mathlib. The package constructs the subordinator and the two-sided family from Poisson samples, verifies their càdlàg pure-jump paths and stationary independent increments, and proves the energy estimates for \(\nu\). For these processes Lean proves that path regularity of the canonical \(1\)-potential \(U^1\mu\) forces \(E_\lambda(\mu)\to0\) for every finite positive measure \(\mu\) of finite \(1\)-energy, the direction of Rao's theorem used here. In particular, some bounded, integrable truncation of \(U^1\nu\) is excessive and fails to be path-regular. The sole external potential-theory input in the Lean deductions of Theorem~\ref{thm:main} and Corollary~\ref{cor:reflection} is Blumenthal--Getoor \cite[Chapter~VI, Theorem~(4.9)]{BG}. Lean assumes explicitly that if the process killed at an independent exponential time of rate one satisfies \(\HH\), then each of its bounded, Lebesgue-integrable excessive functions is path-regular. The written proof of Proposition~\ref{prop:energy} uses both Rao \cite[Theorem~1]{Rao} and Blumenthal--Getoor. A Lean proof for arbitrary conservative real Lévy processes with Lebesgue resolvent densities remains to be given.

Alex developed the construction and its Fourier estimates and prepared the initial draft. Wei Sun reviewed the mathematical arguments and revised the manuscript jointly with Alex. Sun takes full responsibility for the mathematics and the text.

\end{document}